\documentclass[12pt,twoside]{article}
\usepackage[english]{babel}
\usepackage[utf8]{inputenc}
\usepackage[T1]{fontenc}
\usepackage{amsmath}
\usepackage{cite}
\usepackage{amssymb,amsfonts}
\usepackage{graphicx}
\usepackage{times,amscd}
\usepackage{url}
\usepackage{tikz}
\usepackage{mathtools}
\usepackage{float} 
\usepackage{caption}
\usepackage[colorlinks=true,
            linkcolor=blue,
            citecolor=blue,
            urlcolor=blue]{hyperref}
\newtheorem{theorem}{Theorem}[section]

\newtheorem{exmple}[theorem]{Example}
\newtheorem{defn}[theorem]{Definition}
\newtheorem{rmrk}[theorem]{Remark}

\newcommand{\bE}{\mathbf{E}}

\newcommand{\bH}{\mathbf{H}}

\newcommand{\ba}{\mathbf{a}}

\newcommand{\be}{\mathbf{e}}

\newcommand{\bu}{\mathbf{u}}

\newcommand{\bx}{\mathbf{x}}
\newcommand{\by}{\mathbf{y}}

\newcommand{\HYP}{\bH^3}
\newcommand{\EUC}{\bE^3}

\begin{document}
\pagestyle{myheadings}
\markboth{\centerline{Emil Moln\'ar, Jen\H o Szirmai and Arnasli Yahya}}
{A New Hyperbolic Orientable Space Form Series}

\title{A New Hyperbolic Orientable Space Form Series with Prismatic Fundamental Domains}
\author{Emil Moln\'ar$^{1}$, Jen\H o Szirmai$^{1}$ and Arnasli Yahya$^{2}$\\
\small $^{1}$ Department of Algebra and Geometry, Institute of Mathematics,\\
\small Budapest University of Technology and Economics,\\
\small M\H{u}egyetem rkp. 3., H-1111 Budapest, Hungary\\
\small $^{2}$ Analysis and Geometry Research Group, Faculty of Mathematics and Natural Sciences,\\
\small Institut Teknologi Bandung, Jl. Ganesha 10, Bandung 40132, Indonesia,\\ 
\small emolnar@math.bme.hu, \ szirmai@math.bme.hu, \ arnasli\_yahya@itb.ac.id}

\date{}

\maketitle

\begin{abstract}
In our presentation and Proceedings paper \cite{MSzY2026} Moln\'ar et al. (2026-2027), we
sketchily constructed some infinite series of hyperbolic space forms and twice punctured
(for ``Quantum Dots'') ``almost'' space forms $\boldsymbol{F}=\HYP/G$ with prismatic fundamental domains
$\boldsymbol{F}$ on the base of twice truncated Coxeter reflection simplices for further investigations.
In this paper, we choose one orientable series from them, where the prismatic domains will
be generated by $2t+1=q$ half-screw motions ($t=1,2,\ldots\in\mathbf N$ natural numbers).
Truncation side face pairs and base to top screw motion will also be introduced by
Poincar\'e method with angular conditions to guarantee the fixed-point-free action of the
fundamental group $\boldsymbol{G}$, generated by the face pairing mappings on $\boldsymbol{F}$. Our figures in Section 3 will
show the exact constructions for $q=3,5$. The existences of non-isometric space forms, for further natural parameter
$q=2t+1$ and $0<u\leq t$, is also proved by induction, iff $u$ and $q$ are coprime. A parametric-algorithmic presentation of fundamental group is also given. These seem to be the simplest constructions until now.
\end{abstract}

\noindent\textit{Key words:} Hyperbolic orientable space form series, Poincar\'e method,
Coxeter reflection groups by twice truncated orthoschemes, parametric-algorithmic presentation of the fundamental group.\\
\noindent\textit{MSC 2020:} 57K32 (primary); 57M60, 53A35, 20F55 (secondary).

\section{Introduction. A Euclidean Pattern: Cube Tiling and 3-Torus, its Characteristic Orthoscheme as Projective Coordinate System}

\begin{figure}[H]
\centering
\includegraphics[width=0.9\textwidth]{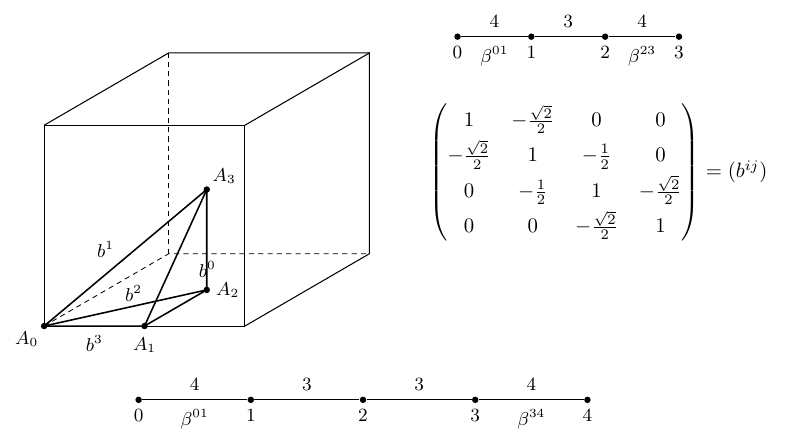}
\caption{Cube tiling in $\mathbf{E}^3$ and its symbols: Coxeter--Schl\"afli (C-Sch)
diagram and matrix. These can be analogously imagined for the diagram of $\mathbf{E}^4$}
\label{Fig.1}
\end{figure}

The Coxeter--Bachmann reflection geometry can be considered at the Euclidean cube tiling  (Fig.~\ref{Fig.1}) through its characteristic simplex, as projective coordinate tetrahedron
$b^0b^1b^2b^3\sim A_0A_1A_2A_3$ (where $A_iA_jA_k=b^l$ for
$\{i,j,k,l\}=\{0,1,2,3\}$, as usual for vertices $A_i$ and faces $b^j$ of a tetrahedron).
We assume that the Coxeter--Schl\"afli angle matrix (C-Sch briefly, or cosine matrix)
\begin{equation}
(-\cos(b^i b^j))=(\langle b^i,b^j\rangle)=:(b^{ij}).
\tag{1.1}
\label{Eq.1.1}
\end{equation}

This defines a symmetric bilinear scalar product and its (polar) plane-to-(pole) point
polarity by $V_4\to V^4$ form $\to$ vector linear symmetric mapping (between dual real
$\mathbf R$-spaces). $V_4$ describes the planes, $V^4$ does the points (both up to a real
factor). \textcolor{black}{Accordingly, a plane is denoted by a lowercase letter followed by its
representing linear form in parentheses, e.g.\ $u(\boldsymbol{u})$ with
$\boldsymbol{u}\in V_4$; analogously, a point is denoted by a capital letter
followed by its representing vector, e.g.\ $X(\bx)$ with $\bx\in V^4$. Both
$\boldsymbol{u}$ and $\bx$ are determined only up to a non-zero real factor,
and $X$ lies on $u$ iff $\bx\boldsymbol{u}=0$.}
Here $(b^i b^j)$ denotes the angle of faces $b^i,b^j$; by convention let
$(b^i b^i)=180^\circ=\pi$, $(\text{for any } i,j \in \{0,1,2,3 \} $. Orthogonality and angle measure for planes $u(\boldsymbol{u})$, $v(\boldsymbol{v})$ by
\begin{equation}
\cos(uv)=-\frac{\langle\boldsymbol{u},\boldsymbol{v}\rangle}
{\sqrt{\langle\boldsymbol{u},\boldsymbol{u}\rangle\langle\boldsymbol{v},\boldsymbol{v}\rangle}}
\tag{1.2}
\label{Eq.1.2}
\end{equation}
is also standard (but will be more useful for the hyperbolic space $\HYP$ with specific scalar product $\langle~,~\rangle$ and complex extension).

Imagine the face normal vectors, directed into the inside, and the $V^3$ coordinate system
$E_0E_1E_2E_3$ translated into the unit point of the fourth, now 0-axis. So we get the
usual homogeneous point coordinates
$x=x^1/x^0$, $y=x^2/x^0$, $z=x^3/x^0$, or more preferred in row matrices
$(1,x,y,z)\sim(x^0,x^1,x^2,x^3)$ up to real proportionality (by rays) for projective
space $\mathbf P^3$ \textcolor{black}{(and up to positive proportionality for projective sphere $\mathbf S^3$ for some homogeneous Thurston geometries)}.
The vector class
\begin{equation}
\bx=(x^0,x^1,x^2,x^3)(\be_0,\be_1,\be_2,\be_3)^*
=x^i\be_i.
\tag{1.3}
\label{Eq.1.3}
\end{equation}
with the basis $(\be_j)^*$ in transposed column matrix, and with row--column multiplication,
characterizes ideal or infinitely far point $\prescript{\infty}{}{X}$ iff $x^0=0$. The above coordinate system
$E_0E_1E_2E_3$ becomes a projective coordinate simplex
$E_0\,\prescript{\infty}{}{E_1}\,\prescript{\infty}{}{E_2}\,\prescript{\infty}{}{E_3}$ with the ideal point $\prescript{\infty}{}{E_i}$ of the $i$-axis ($i=1,2,3$).
The basis forms $\be^j$ of the dual space $V_4$ will be prescribed (formally for the ideal plane
$\be^0$ by
\begin{equation}
  \be_i \boldsymbol{e}^j =\delta_i^j,\qquad (\text{Kronecker delta}, \ i,j=0,1,2,3).
\tag{1.4}
\label{Eq.1.4}
\end{equation}

This is in accordance with the general convention of the first paragraph of this chapter.
But in contrast to (\ref{Eq.1.1}) we require
\begin{equation}
\langle\boldsymbol{e}^0,\boldsymbol{e}^i\rangle=0,\qquad (i=0,1,2,3),
\tag{1.5}
\label{Eq.1.5}
\end{equation}
i.e.,\ in Euclidean projective metric space, the ideal plane shall be orthogonal to all planes,
also to itself.

%
Let us diagonalise only its quadratic form to symbol $(4,3,4)$, starting with
Einstein--Schouten summing index convention (as in (\ref{Eq.1.3}), too):
\begin{equation}
\begin{aligned}
u_i b^{ij}u_j
&=u_0b^{00}u_0+2u_0b^{01}u_1+\cdots+u_3b^{33}u_3\\
&=u_0^2-\sqrt2\,u_0u_1+u_1^2-u_1u_2+u_2^2-\sqrt2\,u_2u_3+u_3^2\\
&=\left(u_0-\frac{\sqrt2}{2}\,u_1\right)^2
+\frac12(u_1-u_2)^2
+\left(\frac{\sqrt2}{2}\,u_2-u_3\right)^2,
\end{aligned}
\tag{1.6}
\label{Eq.1.6}
\end{equation}
we get the sum of three squares. This characterizes the signature $(+++~0)$, or $(0+++)$,
i.e.,\ the Euclidean space geometry $\EUC$.

First, analyze the cube tiling, so the 3-Torus in Fig.~\ref{Fig.1} by the characteristic orthoscheme by vertices $A_0(\ba_0=(1,0,0,0))$ a cube vertex; $A_1(\ba_1=(1,\frac12,0,0))$ cube edge midpoint;
$A_2(\ba_2=(1,\frac12,\frac12,0))$ face centre; $A_3(\ba_3=(1,\frac12,\frac12,\frac12))$
the cube centre in the cube coordinate system $O=A_0,E_1,E_2,E_3$ as follows.

The (Kronecker) equation $(\ba_i\boldsymbol{b}^j)=\delta_i^j$ provides for the side face forms
$\boldsymbol{b}^j$ (also geometrically), as column matrices (in the cube system
$(\boldsymbol{e}^0,\boldsymbol{e}^1,\boldsymbol{e}^2,\boldsymbol{e}^3)$:
\begin{equation}
\begin{aligned}
\boldsymbol{b}^0&=(1,-2,0,0)^*,&
\boldsymbol{b}^1&=(0,2,-2,0)^*,\\
\boldsymbol{b}^2&=(0,0,2,-2)^*,&
\boldsymbol{b}^3&=(0,0,0,2)^*,\\
&|\boldsymbol{b}^0| =2, \quad |\boldsymbol{b}^1|=\sqrt8, \quad |\boldsymbol{b}^2|=\sqrt8, \quad |\boldsymbol{b}^3|=2.
\end{aligned}
\tag{1.7}
\label{Eq.1.7}
\end{equation}

We can easily check that for the scalar products of unit forms $\boldsymbol{b}^j/|\boldsymbol{b}^j|$ the matrix
$(b^{ij})$ in Fig.~\ref{Fig.1} is valid, indeed. But this Coxeter's procedure will be much more effective
for $d$-dimensional non-Euclidean geometries. The tilings generated by reflections on the sides
of truncated orthoscheme simplices of symbol $(2q,2q,2q)$ by diagram (\ref{Eq.2.2}) will be our main
tool by Fig.~\ref{Fig.2}.

In this introductory chapter we mention the general equation of the polarity yet: A plane
$u(\boldsymbol{u}=\boldsymbol{b}^i u_i)$ has its pole $u_\bullet=U(\boldsymbol{u}_\bullet=\bu=u_i b^{ij}\ba_j)$.
Furthermore, the general formula of reflection in axis plane $a(\boldsymbol{a})$ with its pole $A(\ba)$ is
\begin{equation*}
\sigma(a(\boldsymbol{a}),A(\ba)):X(\bx)\rightarrow X^\sigma(\bx^\sigma)=:Y(\by),
\quad
\by=\bx-\frac{2(\bx\boldsymbol{a})\ba}{(\ba\boldsymbol{a})}~~\text{for points;}
\end{equation*}
\begin{equation}
\text{and for planes:}~u(\boldsymbol{u})\mapsto u^\sigma(\boldsymbol{u}^\sigma)=:v(\boldsymbol{v}),
\quad
\boldsymbol{v}=\boldsymbol{u}-\frac{2\boldsymbol{a}(\ba\boldsymbol{u})}{(\ba\boldsymbol{a})}.
\tag{1.8}
\label{Eq.1.8}
\end{equation}

The hyperbolic angle metric for planes $u(\boldsymbol{u})$ and $v(\boldsymbol{v})$ and the distance metric for points
$X(\bx),Y(\by)$ will be uniformly expressed: for angles by (\ref{Eq.1.2}), but now also for plane distances
by complex extension through complex exponential. We can compute the inverse matrix of
$(b^{ij})$, denoted by $(b^{ij})^{-1}=(a_{ij})$, according to existing inverse polarity and
scalar product $\langle,\rangle$ in $V_4$, so in $V^4$.

So the distance $d(\bx,\by)=:|XY|$ of points $X(\bx),Y(\by)$ (and also its complex extension) can be
computed as well:
\begin{equation}
\cosh\left[\frac{d(\bx,\by)}{k}\right]
=-\frac{\langle \bx,\by\rangle}{\sqrt{\langle \bx,\bx\rangle \langle \by,\by\rangle}},~\text{with}~ k=\sqrt{-\frac1K}.
\tag{1.9}
\label{Eq.1.9}
\end{equation}
$K$ is the negative sectional curvature, so $k$ is the natural length unit (to be\\ measured in praxis). For more introductory details see also our recent review paper Katona et al. (2026) \cite{Katona2026}.

\section{A New Coxeter Group Series $(2q,2q,2q)$, the Corresponding Truncated Orthoschemes and the Fundamental Domain by Plane Reflections}
\begin{figure}[htbp]
\centering
\includegraphics[width=0.8\textwidth]{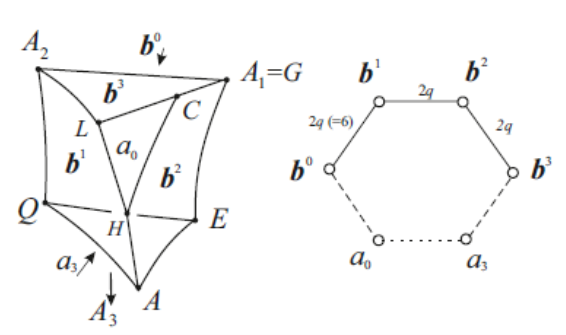}
\includegraphics[width=0.8\textwidth]{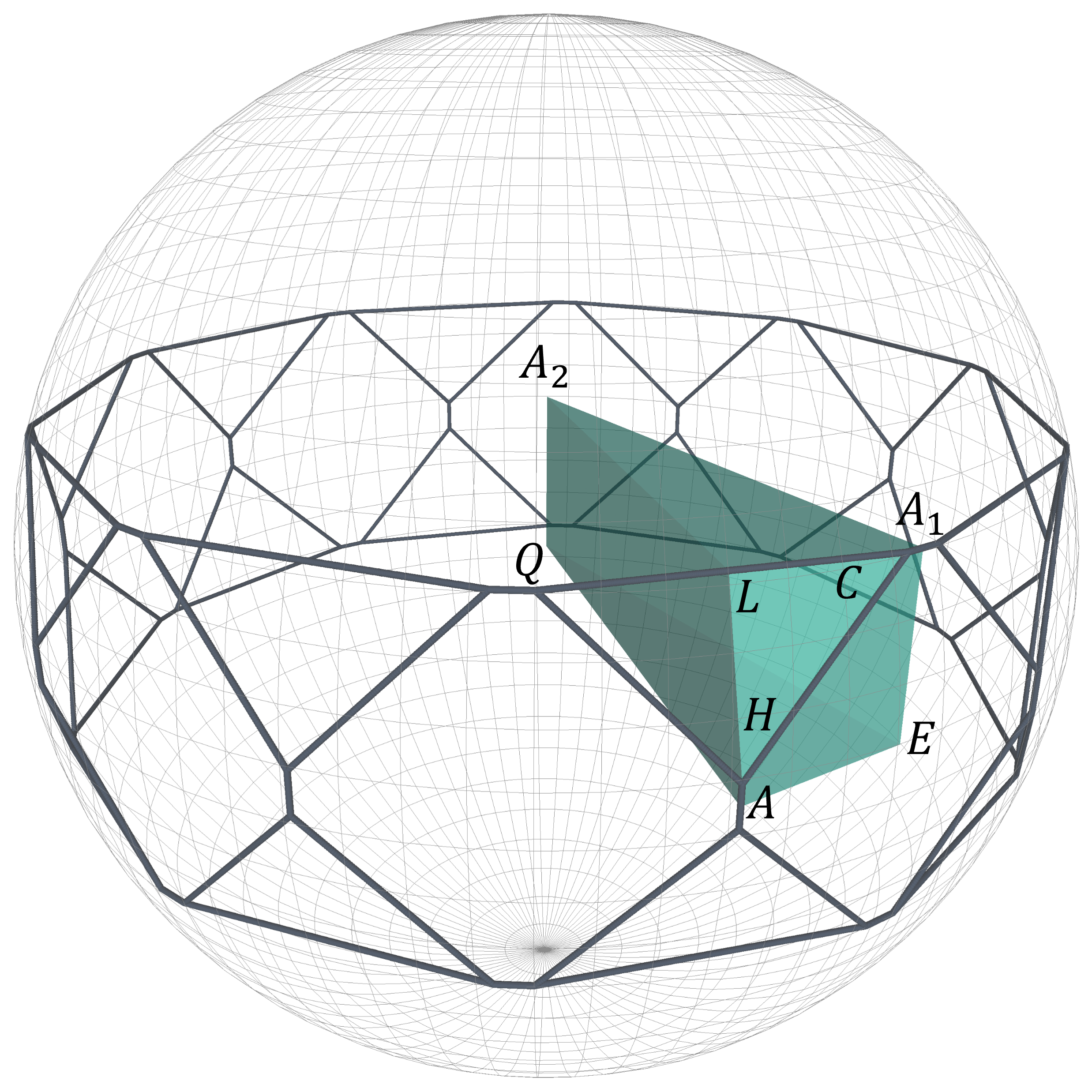}
\caption{From the original paper Moln\'ar (1984, 1987), here with modified denotations of the reflection planes. Then you see the fundamental domain of our manifold
$O_{tu}^3$ ($t=2$, $q=5$, $u=1$) in Beltrami-Cayley-Klein (B-C-K) model of $\mathbf{H}^3$ as Dirichlet-Voronoi (D-V) cell of point $Q$
($= b^0\cap b^1\cap a_3$) by the extended Coxeter reflection group (see also Figs.~\ref{Fig.4a}--\ref{Fig.4b}).}
\label{Fig.2}
\end{figure}

In the following we consider only doubly truncated orthoscheme of starting Coxeter--Schl\"afli (C-Sch) diagram (with $2q=6$):
{\setlength{\abovedisplayskip}{3pt}%
 \setlength{\belowdisplayskip}{3pt}%
\begin{equation}
\vcenter{\hbox{\begin{tikzpicture}[pt/.style={circle,fill,inner sep=1.1pt}]
  \foreach \i in {0,1,2,3} \node[pt] (n\i) at (\i*1.1,0) {};
  \draw (n0) -- (n1) -- (n2) -- (n3);
  \path (n0) -- node[above,font=\small]{$2q$} (n1);
  \path (n1) -- node[above,font=\small]{$6$} (n2);
  \path (n2) -- node[above,font=\small]{$6$} (n3);
  \foreach \i in {0,1,2,3} \node[below,font=\small] at (n\i) {$b^{\i}$};
\end{tikzpicture}}}
\qquad q=2t+1=3,5,7,9,\ldots
\tag{2.1}\label{Eq.2.1}
\end{equation}}%
and the matrix
{\setlength{\abovedisplayskip}{3pt}%
 \setlength{\belowdisplayskip}{3pt}%
\begin{equation}
\renewcommand{\arraystretch}{1.1}
\begin{bmatrix}
 1 & -\cos\frac{\pi}{2q} & 0 & 0\\
 -\cos\frac{\pi}{2q} & 1 & -\cos\frac{\pi}{2q} & 0\\
 0 & -\cos\frac{\pi}{2q} & 1 & -\cos\frac{\pi}{2q}\\
 0 & 0 & -\cos\frac{\pi}{2q} & 1
\end{bmatrix}.
\tag{2.2}\label{Eq.2.2}
\end{equation}}%
Then, we complete the starting (C-Sch) diagram in (\ref{Eq.2.1}) by truncation planes
$a_0$ ($\boldsymbol{a}_0$) and $a_3$ ($\boldsymbol{a}_3$), as in Fig.~\ref{Fig.2}.
Our projective metric provides the signature of the scalar product, now in a more elegant way, by
the main minor determinants of (\ref{Eq.2.2}) with angle $\pi/2q=:\zeta$. We check the signature
$(+++ -)$ by main minor determinants to (\ref{Eq.2.1})--(\ref{Eq.2.2}), or by Gram--Schmidt orthogonalisation
(diagonalisation), as follows:
\begin{equation}
\begin{aligned}
&1;\quad \sin^2\zeta\in(0,\tfrac14];\qquad
1-2\cos^2\zeta=-\cos(2\zeta)\in(-1,-\tfrac12];\\
&B=\det(\langle \boldsymbol{b}^i,\boldsymbol{b}^j\rangle)
=\sin^4\zeta-\cos^2\zeta
=(\sin^2\zeta-\cos\zeta)(\sin^2\zeta+\cos\zeta)
\in(-1,-\tfrac{11}{16}]
\end{aligned}
\tag{2.3}
\label{Eq.2.3}
\end{equation}
with sign changes $+~\to~+~\to~-~\to~-$, i.e.,\ with signature $(++-+)=(+++-)$ indeed, also in general by
(\ref{Eq.2.1}-\ref{Eq.2.3}).
\section{Our New Constructions}
\begin{figure}[htbp]
\centering
\includegraphics[width=\textwidth]{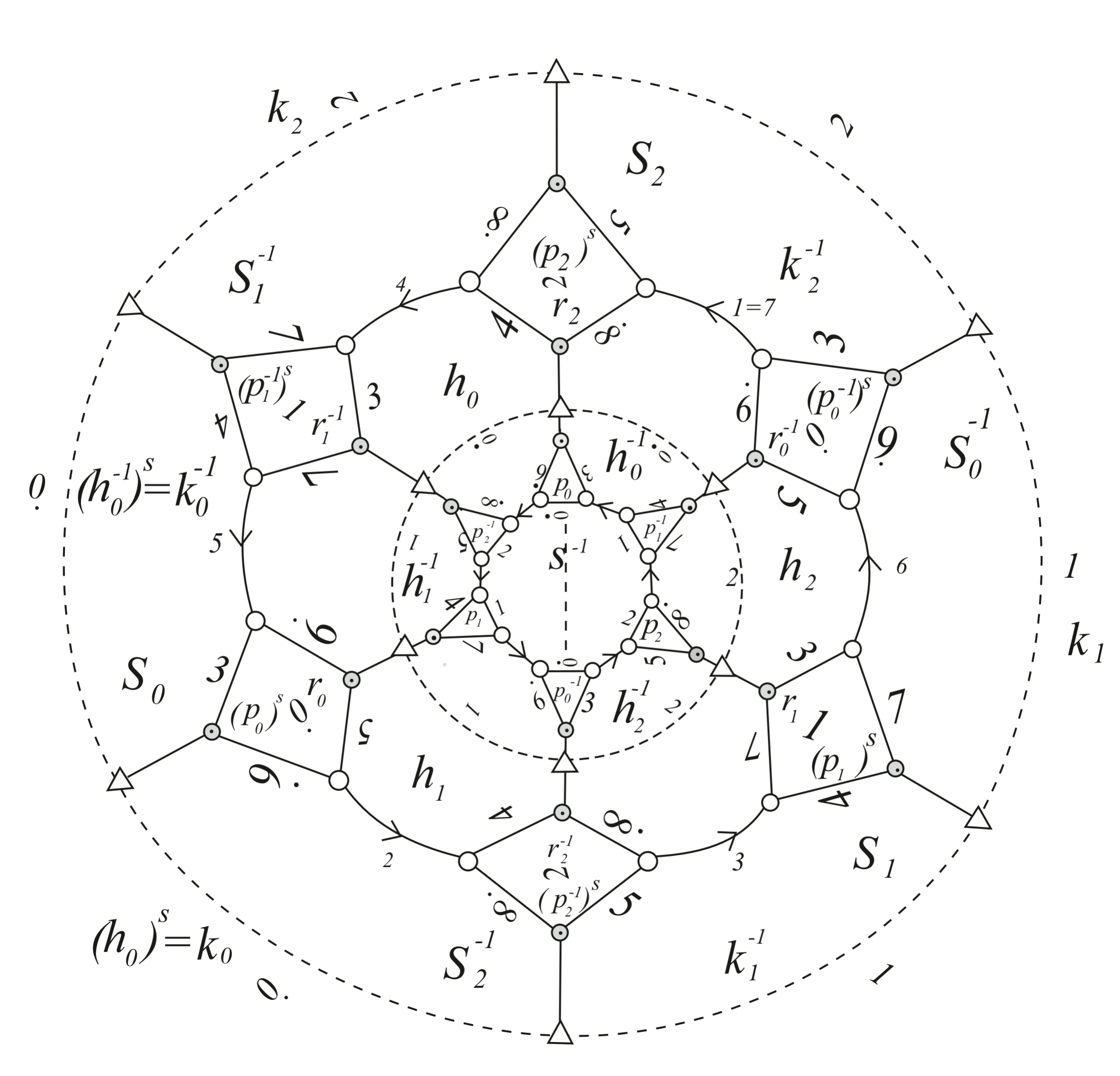}
\caption{Orientable manifold series generated by $2t+1=q=3$
    half-screw motions $\mathbf{h}_i:h_i^{-1} \to h_i$ ($i=0,1,2$), ``truncation translations'' $\mathbf{p}_i,\mathbf{r}_i$ by ``opposite rule''
    and bottom to top screw is denoted by $\boldsymbol{s}$, first with screw angle $2\pi/3$
    (then isometrically, also with angle $4\pi/3$).}
    \label{Fig.3}
\end{figure}

First, we start with the simplest case $t=u=1$, $q=3$, i.e., with hexagonal disc fundamental polyhedron (Fig.~\ref{Fig.3} by Fig.~\ref{Fig.2}) for orientable manifold $O^3_{tu}=O^3_{11}$.
The method is typical, we follow it also in the general construction.
\raggedbottom
The corresponding ``reduced'' presentation of the above fundamental group 
to domain between ``extended circles'' provides the key relation
of length $12=4q$ \textcolor{black}{to arrowed edge class (arrow up) as follows:}
\begin{equation*}
\begin{aligned}
\textcolor{black}{\mathsf{O}_1^3=\mathsf{H}_1^3}=
&\big\{
\mathbf{h}_0,\mathbf{h}_1,\textcolor{black}{{\mathsf{h}}_2\ \text{(half-screw motions)}};
\ \mathbf{S}_0,\mathbf{S}_1,\mathbf{S}_2\ \text{(translations by ``opposite rule'')};\\ 
&\ \mathbf{s}\ \text{(screw motion of angle }2\pi/3\text{)} -\\ &\textcolor{black}{\text{then come relations to arrowed ($\Delta$: empty arrow, $\uparrow$: arrow up, as in our figures)}}\\
&\text{and numbered edge classes}\\
&\textcolor{black}{\mathbf{1}\ \Delta} \textcolor{black}{=(\mathfrak{h}_0^2\mathfrak{h}_1^2\mathfrak{h}_2^2)}~
\textcolor{black}{\mathsf{\uparrow=}}\,\textcolor{black}{(\mathfrak{h}_0\mathfrak{s}\,\mathfrak{h}_1^{-1}\mathfrak{s})}\textcolor{black}{(\mathsf{h}_2\mathsf{s}\,\mathsf{h}_0^{-1}\mathsf{s})}\textcolor{black}{(\mathfrak{h}_1\mathfrak{s}\,\mathfrak{h}_2^{-1}\mathfrak{s})}\\
&\textcolor{black}{\mathsf{3}}\textcolor{black}{=(\mathfrak{S}_0\mathfrak{s}^{-1}\mathfrak{h}_0\mathfrak{S}_1\mathfrak{h}_2^{-1}\mathfrak{s})}~
\mathbf{4}\!=(\mathbf{S}_1\mathbf{s}^{-1}\mathbf{h}_1\mathbf{S}_2\mathbf{h}_0^{-1}\mathbf{s})~\mathbf{5}\!=(\mathbf{S}_2\mathbf{s}^{-1}\mathbf{h}_2\mathbf{S}_0\mathbf{h}_1^{-1}\mathbf{s}) \\ &\textcolor{black}{\mathsf{6}}\textcolor{black}{=(\mathfrak{S}_0\mathfrak{s}^{-1}\mathfrak{h}_0^{-1}\mathfrak{S}_0\mathfrak{h}_1)}~\mathbf{7}\!=(\mathbf{S}_1\mathbf{s}^{-1}\mathbf{h}_2^{-1}\mathbf{S}_1^{-1}\mathbf{h}_1\mathbf{s})~\mathbf{8}\!=(\mathbf{S}_2\mathbf{s}^{-1}\mathbf{h}_2^{-1}\mathbf{S}_2^{-1}\mathbf{h}_0\mathbf{s}) \big\}.\\
&\text{e.g.,}\quad
\mathbf{S}_0:(p_0^{-1})^{\mathbf{s}} \cup r_0^{-1} \to  (p_0)^{\mathbf{s}} \cup r_0;
\quad
\mathbf{S}_0=\mathbf{s}^{-1}\mathbf{p}_0\mathbf{s}=\mathbf{r}_0,\\
&\textbf{according to~} \mathbf{1}~
\textcolor{black}{\mathsf{0}}\!=\textcolor{black}{\mathfrak{p}_0\mathfrak{s}\,\mathfrak{r}_0^{-1}\mathfrak{s}^{-1}}.
\end{aligned}
\end{equation*}
\textbf{Remark:}
\textit{
The new type letters ($\mathfrak{Gothic~type}$) and $\mathsf{sans~serif}$ (for relation $\mathsf{3\!=}$ to edge class $3$) will be the most important.
They determine the whole construction; see also the following
algorithmic-parametric construction that inductively (by $t$ and $u$) proves
the existence of manifold $\mathbf{O}_{tu}^{3}$ for any $t$ and
$u=1,2,\ldots,t$ coprime to $q=2t+1$. See also later on (without new type letters in Section 4).}\\
For the basic presentation of the fundamental group of our general 
parametric orientable manifold $O^3_{tu}$, we concretise first $t=2$, $q=5$, $u=1$ (with screw motion $\mathbf{s}$ of angle $2\pi u/q=2\pi/5$)
on the former analogy (instead of $\mathsf{3}\!=$ relation), now numbered relation $\mathsf{0}\!=$ (to edge class $0$) will be important:
\begin{equation*}
\begin{aligned}
&\textcolor{black}{\mathsf{O}^3_{tu}=\mathsf{O}^3_{21}=}\textcolor{black}{\big\{}\textcolor{black}{\mathsf{h}_0,\mathsf{h}_1,\mathsf{h}_2,\mathsf{h}_3,\mathsf{h}_4\ \text{(half-screw motions)};}~ \textcolor{black}{\mathsf{p}_0,\mathsf{p}_1,\mathsf{p}_2,\mathsf{p}_3,\mathsf{p}_4;}\\ &\ \textcolor{black}{\mathsf{r}_0,\mathsf{r}_1,\mathsf{r}_2,\mathsf{r}_3,\mathsf{r}_4\ \text{(translations with ``opposite rule'')};}\\ &\textcolor{black}{\mathsf{s}_u=\mathsf{s}_1=\mathsf{s}\ \text{(screw motion of angle }2\pi u/q=2\pi/5\text{)}}-\text{arrowed and numbered relations}\\
&\textcolor{black}{\mathbf{1}}\ \textcolor{black}{\mathsf{\Delta}\!\! =~}\textcolor{black}{\mathfrak{h}_0^2\mathfrak{h}_1^2\mathfrak{h}_2^2\mathfrak{h}_3^2\mathfrak{h}_4^2}~\textcolor{black}{\mathsf{\uparrow}\!\!=~}\textcolor{black}{(\mathfrak{h}_0\mathfrak{s}\,\mathfrak{h}_1^{-1}\mathfrak{s}) (\mathfrak{h}_2\mathfrak{s}\,\mathfrak{h}_3^{-1}\mathfrak{s})} \textcolor{black}{(\mathsf{h}_4\mathsf{s}\,\mathsf{h}_0^{-1}\mathsf{s})} \textcolor{black}{(\mathfrak{h}_1\mathfrak{s}\,\mathfrak{h}_2^{-1}\mathfrak{s}) }\textcolor{black}{(\mathfrak{h}_3\mathfrak{s}\,\mathfrak{h}_4^{-1}\mathfrak{s})}\\
&\textcolor{black}{\mathsf{0}\!=~}\textcolor{black}{\mathfrak{p}_0\mathfrak{s}\mathfrak{r}_0^{-1}\mathfrak{s}^{-1}}~1\!\!=\!\mathbf{p}_1\mathbf{s}\mathbf{r}_1^{-1}\mathbf{s}^{-1}~2\!=\mathbf{p}_2\mathbf{s}\mathbf{r}_2^{-1}\mathbf{s}^{-1}~3\!=\mathbf{p}_3\mathbf{s}\mathbf{r}_3^{-1}\mathbf{s}^{-1}~4\!=\mathbf{p}_4\mathbf{s}\mathbf{r}_4^{-1}\mathbf{s}^{-1}\\
&\textcolor{black}{\mathsf{(q=)5\!=}}\textcolor{black}{\mathfrak{p}_0\mathfrak{h}_0\mathfrak{r}_2\mathfrak{h}_3^{-1}}~6\!=\mathbf{p}_1\mathbf{h}_1\mathbf{r}_3\mathbf{h}_4^{-1}~7\!=\mathbf{p}_2\mathbf{h}_2\mathbf{r}_4\mathbf{h}_0^{-1}~8\!=\mathbf{p}_3\mathbf{h}_3\mathbf{r}_0\mathbf{h}_1^{-1}~9\!=\mathbf{p}_4\mathbf{h}_4\mathbf{r}_1\mathbf{h}_2^{-1}\\
&\textcolor{black}{\mathsf{(2q=)10\!=~ }}\textcolor{black}{\mathfrak{p}_0\mathfrak{h}_0^{-1}\mathfrak{r}_1\mathfrak{h}_2}~11\!=\mathbf{p}_1\mathbf{h}_1^{-1}\mathbf{r}_2\mathbf{h}_3~12\!=\mathbf{p}_2\mathbf{h}_2^{-1}\mathbf{r}_3\mathbf{h}_4~13\!=\mathbf{p}_3\mathbf{h}_3^{-1}\mathbf{r}_4\mathbf{h}_0~14\!=\mathbf{p}_4\mathbf{h}_4^{-1}\mathbf{r}_0\mathbf{h}_1\textcolor{black}{\big\}}.
\end{aligned}
\end{equation*}

\begin{figure}[p]
\renewcommand{\thefigure}{\arabic{figure}.a}
\centering
\makebox[\textwidth][c]{\includegraphics[width=1.2\textwidth]{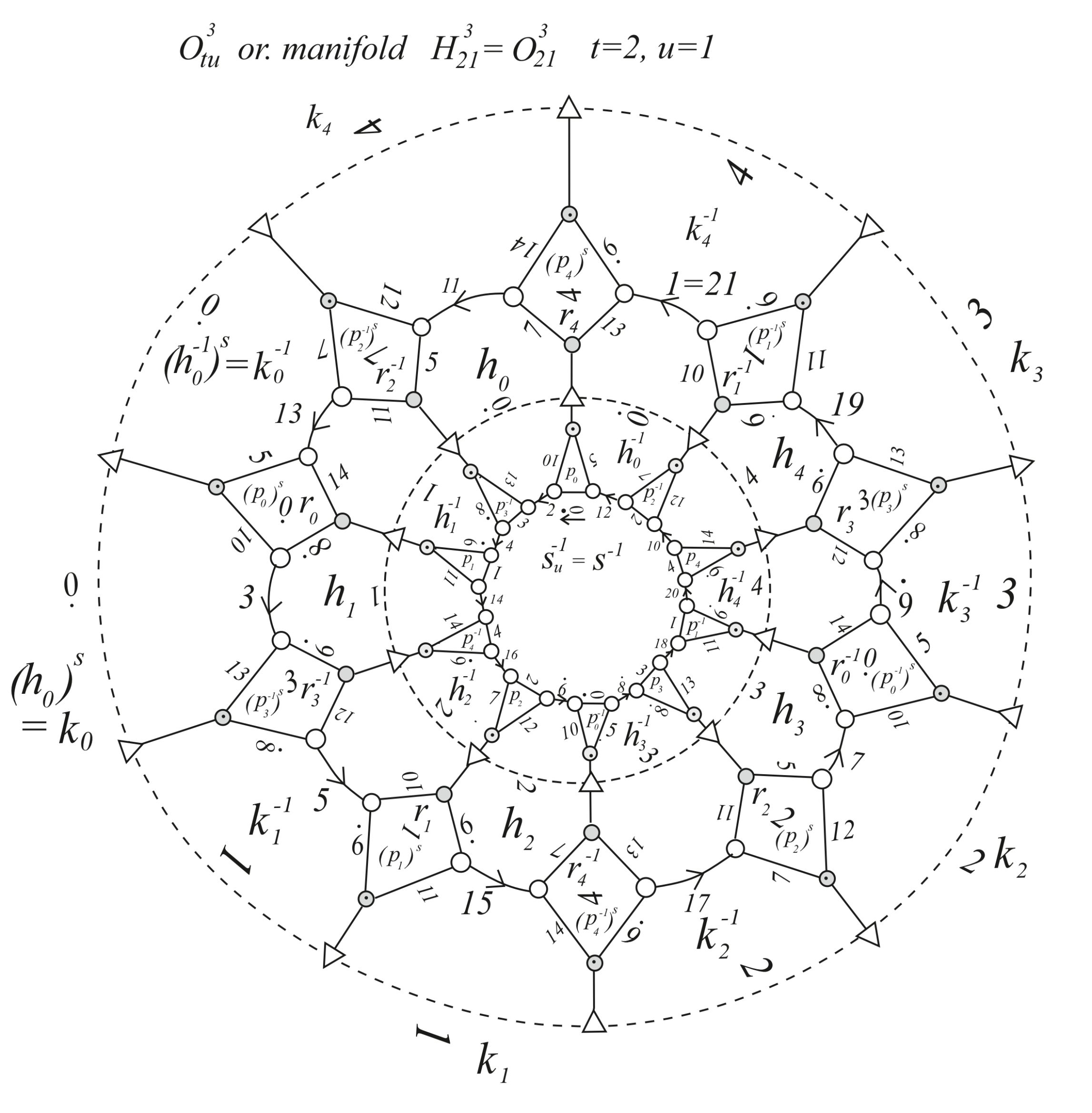}}
\caption{The space form $O^3_{tu}$ for $2t+1=q=5$ with $u=1$
(see Fig.~\ref{Fig.4b} for $u=2$).}
\label{Fig.4a}
\end{figure}
\begin{figure}[p]
\addtocounter{figure}{-1}
\renewcommand{\thefigure}{\arabic{figure}.b}
\centering
\makebox[\textwidth][c]{\includegraphics[width=1.2\textwidth]{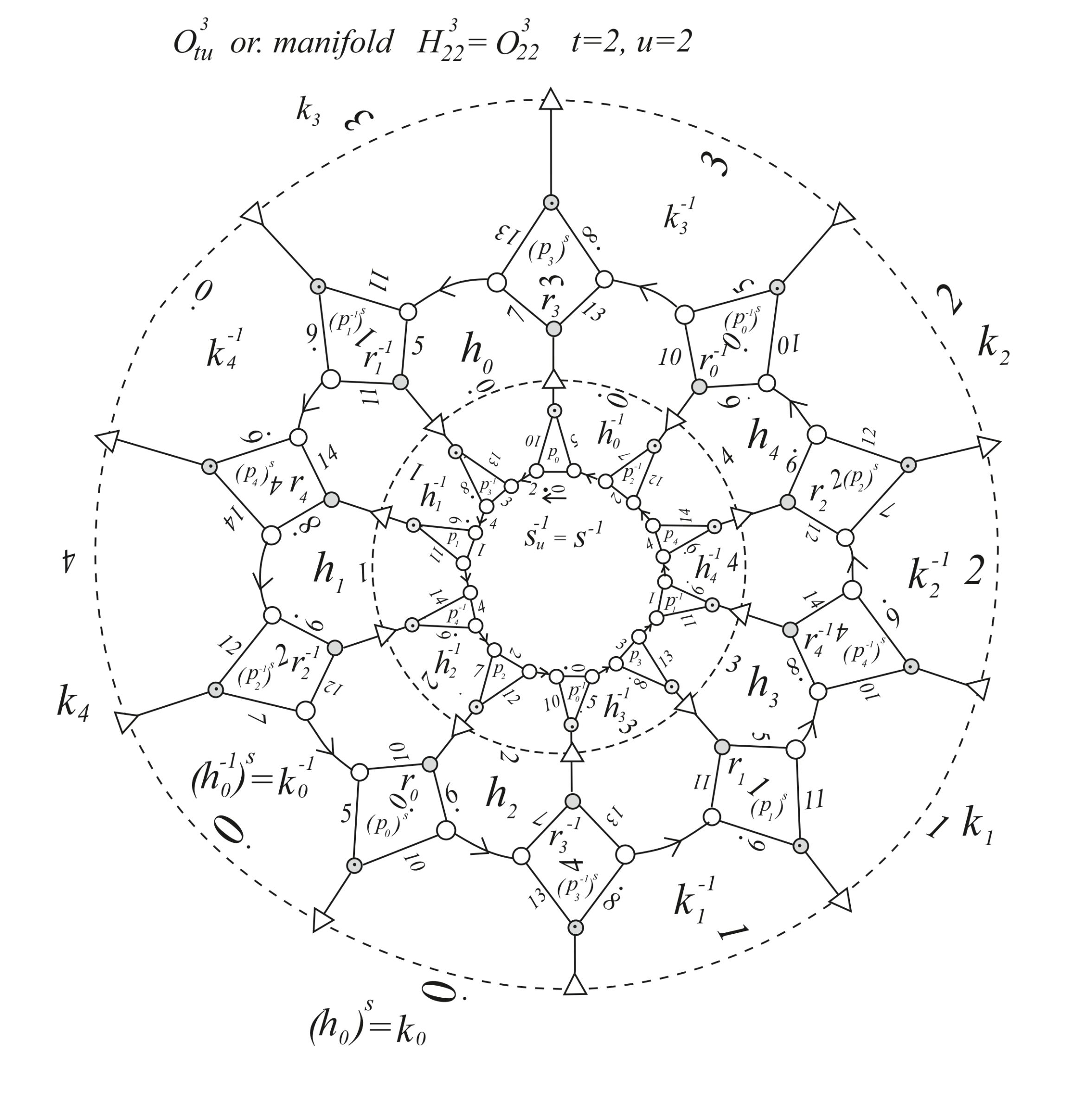}}
\caption{Our two non-isometric space forms for
$2t+1=q=5$ by different $u$-s, $0<u\leq t$, $u$ and $q$ are coprime (here $u=2$; for $u=1$ see Fig.~\ref{Fig.4a}). Else, the key relations $\uparrow=$ to arrowed edge class (arrow up) contradict
to the Poincar\'e manifold condition.}
\label{Fig.4b}
\end{figure}
\section{The General Construction Scheme and Proof of the Existence}
Now, analyse geometrically the general situation of $\mathbf{O}^3_{tu}$ with $q=2t+1$
($t=1,2,3,\ldots\in\mathbb{N}$) and $0<u\leq t$, geometrically, but with Fig.~\ref{Fig.4b}.
It turns out that $u$ and $q$ have to be coprime by the
corresponding $\uparrow=$ relation as above. This will be the necessary
and sufficient condition for the existence of the above orientable
manifold $O^3_{tu}$.

The half-screw generators, each with face pairing
$\mathbf{h}_i:h_i^{-1}\to h_i$ with opposite boundaries for orientation
preserving action (since the identity domain joins the $\mathbf{h}_i$-image domain
$(O^3_{tu})^{\mathbf{h}_i}$ so that the last one lies in the opposite half-space
as the identity one). So the bottom to top screw $s$ is defined to the prismatic fundamental
domain $O^3_{tu}$ with alternating $\Delta$-edges and relation
\begin{equation*}
\mathsf{1}\ \mathsf{\Delta}
\!\!=
\mathfrak{h}_0^2\mathfrak{h}_1^2\ldots \mathfrak{h}_t^2 \mathfrak{h}_{t+1}^2 \ldots \mathfrak{h}_{2t}^{2}~
\text{holds, if } \mathfrak{h}_0=\mathbf{b}^0\mathbf{b}^1\mathbf{b}^2\mathbf{a}_3,
\end{equation*}
as a product of plane reflections of the truncated simplex in Fig.~\ref{Fig.2}.
Then
\begin{equation*}
    \mathbf{h}_i=(\mathbf{b}^0\mathbf{b}^1)^{-2i}\mathbf{h}_0(\mathbf{b}^0\mathbf{b}^1)^{2i}
\quad\text{as usual and}\quad
\mathbf{s}_u=:\mathbf{s}=(\mathbf{b}^0\mathbf{b}^1)^{2iu}(\mathbf{a}_3\mathbf{b}^3)
\end{equation*}
by the reflection geometry. The expressions of translations
$\mathbf{p}_i:p_i^{-1}\to p_i$ and $\mathbf{r}_i:r_i^{-1}\to r_i$
($i=0,1,\ldots,2t$) by ``opposite rule'' would be harder task, but we do not use them,
so their places among $h_i$ and $h_i^{-1}$ faces are automatically determined.
By our convention let the face $r_0$ be neighbour of $(p_0)^\mathbf{s}$
on the other side of top face $b^3$ so face $s$, as in our figures, and let this
be a general rule.

Thus, let $p_i:h_i^{-1}\wedge h_i$ mean that face $p_i$ lies between
$h_{i}^{-1}$ and $h_i$ besides bottom face $s^{-1}$, then by
convention $p_i^{-1}: h_{t+i}\wedge h_{(t+i+1)}^{-1}$ holds.

Analogously, then $r_0:h_u^{-1}\vee h_u$ but besides the upper face $s$ and cyclically
$r_i:h_{u+1}^{-1}\vee h_{u+1}$. By our ``opposite rule''
it holds $r_i^{-1}:h_{u+i+1}\vee h_{u+i+t+1}^{-1},
\quad (i=0,1,2,\ldots,2t),$
indices are taken cyclically, i.e., mod $q$.

After this inductive procedure (by parameter $t$) we are ready to write
the further relations (if $q$ and $u$ are coprime) to arrowed and
numbered edge classes of fundamental polyhedron $O^3_{tu}$:

\[
\mathbf{1}\uparrow=
\mathbf{(}\mathbf{h}_0\mathbf{s}\,\mathbf{h}_u^{-1}\mathbf{s}\mathbf{)}
(\mathbf{h}_{2u}\mathbf{s}\mathbf{h}_{3u}^{-1}\mathbf{s})
(\ldots \mathbf{h}_{qu}^{-1}\mathbf{s})
(\mathbf{h}_{(q+1)u}\mathbf{s}\,\mathbf{h}_{(q+2)u}^{-1}\mathbf{s})
(\ldots \mathbf{h}_{(2q-1)u}^{-1}\mathbf{s}),
\]

as basic relation of length $4q$, iff $q$ and $u$ are coprime.
Then come $3q$ relations each of length $4$
(because of right angles)
\begin{equation*}
    \begin{aligned}
        &\mathbf{1}~\ \!\!(i)\!=\mathbf{p}_i \mathbf{s} \mathbf{r}_i^{-1}\mathbf{s}^{-1} \qquad\text{for }i=0,1,2,\ldots,2t,\\
        &(q+i)\!=\mathbf{p}_i \mathbf{h}_i \mathbf{r}_{-(u+t-i)}\mathbf{h}_{t+1+i}^{-1} \qquad\text{for }i=0,1,2,\ldots,2t,\\
        &(2q+i)\!=\mathbf{p}_i \mathbf{h}_i^{-1}\mathbf{r}_{-(u+t+1-i)}\mathbf{h}_{t+i}\qquad\text{for }i=0,1,2,\ldots,2t.
    \end{aligned}
\end{equation*}

Of course, we have further open problems. But these constructions
(simpler than those known for us so far) are very natural. They are
non-isometric, by the given assumption for parameters $t$ and $u$.
By projective metric and the basic reflection groups, we can compute
all essential metric data. The main sizes and volume of $O^3_{tu}$ and their behavior of $q$ seem to be very interesting.
\section*{Acknowledgement}
The authors are grateful to the anonymous referee colleague for the careful reading
of the manuscript and for the essential suggestions, which helped to improve the paper.

\section*{Tool Use}
The manuscript was typeset in \LaTeX{} using Overleaf. 
During the revision, the AI assistant Claude (Anthropic) was used to check
English grammar and wording, to help with \LaTeX{} typesetting, to redraw
Figure~1 and the Coxeter--Schl\"afli diagram in (2.1) with TikZ from the
authors' original drawings. All mathematical
content, constructions and results are the authors' own, and all AI-assisted
changes were checked by the authors.

\end{document}